\documentclass[12pt,reqno]{amsart}
\advance \topmargin by -\headheight
\advance \topmargin by -\headsep
\evensidemargin \oddsidemargin
\usepackage{amsmath}
\usepackage{amsfonts}
\usepackage{stmaryrd}
\usepackage{amssymb}
\usepackage{amsthm}
\usepackage{csquotes}
\usepackage{xcolor}
\usepackage{mathrsfs}
\usepackage{dsfont}
\usepackage{bm}
\usepackage{cite}
\usepackage{soul}
\usepackage{hyperref}
\usepackage{enumitem}
\usepackage{tikz}
\definecolor{ink}{HTML}{3A4A43}
\usetikzlibrary{calc,arrows,decorations.pathreplacing}

\numberwithin{equation}{section}
\renewcommand\vec{\bm}

\newtheorem{theorem}{Theorem}

\theoremstyle{remark}

\newtheorem{example}{Example}

\theoremstyle{definition}
\newtheorem{definition}[theorem]{Definition}

\usepackage{mathtools}

\title[Convex model theorem]{Convex models and quantitative structures of approximate groups}

\author{Yifan Jing}
\address{Department of Mathematics, The Ohio State University, Columbus OH, 43210 USA. }
\email{jing.245@osu.edu}

\author{Chieu-Minh Tran}
\address{Department of Mathematics, National University of Singapore, Singapore}
\email{trancm@nus.edu.sg}

\renewcommand\vec{\bm}

\begin{document}

\def\ZZ{\mathbb{Z}}
\def\RR{\mathbb{R}}
\def\NN{\mathbb{N}}
\def\QQ{\mathbb{Q}}
\def\FF{\mathbb{F}}
\def\CC{\mathbb{C}}
\def\TT{\mathbb{T}}
\def\supp{\rm supp}

\def\C{\mathcal{C}}
\def\P{\mathcal{P}}
\def\L{\mathcal{L}}
\def\HH{\mathcal{H}}
\def\A{\mathcal{A}}

\def\eps{\varepsilon}

\def\M{\mathrm{Mat}}

\def\xxi{\vec{\xi}}
\def\eeta{\vec{\eta}}
\def\ggamma{\vec{\gamma}}
\def\Supp{\mathrm{Supp}}

\def\TT{\mathbb{T}}
\def\RR{\mathbb R}
\def\d{\,\mathrm d}
\def\ZZ{\mathbb{Z}}
\def\cS{\mathcal{S}}
\def\cY{\mathcal{Y}}

\newcommand{\Fr}[1]{\widehat{#1}}
\newcommand\1{\mathds{1}}

\def\cF{\mathcal{F}}

\begin{abstract}
We announce a convex model theorem for approximate groups and sketch the proofs. 
Suppose $A$ is a $K$-approximate group and admits a finitely additive invariant measure. We show that for every accuracy $\theta$, there are a symmetric $K^C$-approximate group $A'$ which is a subset of $A^C$ and an approximate homomorphism with error $\theta$,
\[
 \varphi:A'\to \mathcal K\ltimes\RR^n,\qquad n\le\log_2K,
\]
where $\mathcal K$ is a compact connected Lie group which acts on $\RR^n$ by rotations, and a tube $\mathcal T$ in $\mathcal K$ with a convex cross section, such that the image of $A'$ is the product of $\mathcal T$ and the unit ball of $\RR^n$. 
For fixed $\theta$, a quasipolynomial number of translates of $A'$ covers $A$. The bound $\log_2K$ is sharp. In particular, this applies to finite approximate groups and to approximate identity neighborhoods in all unimodular locally compact groups.
As applications, we obtain a uniform structure theorem for finite approximate groups and for open and precompact approximate groups, with the sharp rank and quasipolynomial bounds. 
\end{abstract}

\maketitle

Let $K\ge2$ be an integer. A \textbf{$K$-approximate group} is a symmetric subset $A$ of a group such that $1\in A$ and $A^2=\{ab:a,b\in A\}$ is covered by $K$ left translates of $A$, that is,
\[
 A^2\subseteq XA\qquad\text{for a set $X$ with }|X|\le K.
\]
This notion was introduced by Tao \cite{TaoP} to extend the theory of sumsets to noncommutative groups. It plays a central role in the work of Helfgott \cite{Helf} on growth in $\mathrm{SL}_2(\mathbb F_p)$ and of Bourgain and Gamburd \cite{BoGa} on expanders, where it is combined with lower bounds for the dimensions of representations, as in the work of Sarnak and Xue \cite{SX} and of Gowers \cite{Gowers}. The idea is already implicit in earlier work. In the abelian case, it goes back to the theorem of Freiman \cite{Freiman} on sets of integers with small sumset, and to the work of Meyer \cite{Meyer} on what is now called an approximate lattice. In the nonabelian case, it appears in the proof of Gromov's theorem on groups of polynomial growth \cite{Gromov}, since many of the balls in such a group are approximate groups.

For finite $A$, a celebrated theorem by Breuillard, Green, and Tao \cite{BGT} tells us that $A$ is essentially built from a finite group and a nilpotent progression. Carolino \cite{Car} proved a counterpart for approximate groups in locally compact groups, which includes the finite case. For approximate lattices in locally compact groups \cite{BH}, there are structure theorems by Machado \cite{Machado} and Hrushovski \cite{HruL}.

The proof in \cite{BGT} and subsequent works build on the Lie model theorem of Hrushovski \cite{Hru}. Roughly speaking, it says that a finite $K$-approximate group $A$, or more generally one with an invariant measure, is similar to an open subset of a Lie group. More precisely, up to an approximate homomorphism, $A$ and this open subset are each covered by boundedly many translates of the other. The proof passes to an (ultra)limit, where the approximate homomorphism becomes a homomorphism, which is called a \textbf{Lie model}. Hence, there is no explicit bound for the number of translates or for the error.

While Hrushovksi's theorem gives a unified conceptual understanding of approximate group of different types, it leaves much to be desired. Open subsets of Lie groups of different dimensions, or even of the same Lie group, expand at very different rates, and possibly much more than the original set. For example, let $A$ be the set of all orientation-preserving rigid motions of $\RR^n$ that move the origin by at most $1$. If $\mu$ is the Haar measure, and $S$ is a small open ball in the group of rigid motions, then
\[
 \mu(A^2)=2^n\mu(A),\qquad\text{but}\qquad\mu(S^2)\approx2^{n(n+1)/2}\mu(S).
\] Hence, the open subset need not reflect how $A$ itself grows. The goal of this paper is to obtain a finer description, in which the open subset is replaced by a set which expands about as much as $A$ does. 

Our main result, the convex model theorem (Theorem~\ref{convexmodel}), achieves this for every $A$ with a measure which is invariant from both sides, with a set whose doubling is polynomial in $K$, and whose preimage lies in a fixed power of $A$. As a consequence of the method, we get quasipolynomial bounds in the structure theorems for approximate groups in several settings.

\subsection{The convex model theorem}\label{sec:motto}
Let us first look at two examples.

\begin{figure}[ht]
\centering
\begin{tikzpicture}[>=stealth]
 \begin{scope}[xshift=-4.75cm]
  \shade[ball color=black!4,opacity=.55] (0,0) circle (1.3);
  \draw[black!70,thin] (0,0) circle (1.3);
  \draw[black!35,very thin] (-1.3,0) arc (180:360:1.3 and .746);
  \filldraw[fill=ink!30,draw=black,semithick] (0,.922) ellipse (.65 and .373);
  \fill[black] (0,1.065) circle (1.1pt);
  \draw[black,thin] (0,1.065)--(.61,.8);
  \node[inner sep=1pt] at (.2,.8) {\small $r$};
  \draw[black!70,thin] (0,1.3)--(0,1.62);
  \draw[->,black] (-.24,1.5) arc (200:500:.25 and .09);
  \node[inner sep=2pt,right] at (.27,1.55) {\small $H$};
  \node at (0,-2.05) {\small (a)};
 \end{scope}
 \node[inner sep=0] at (0,0) {\includegraphics[width=5.4cm]{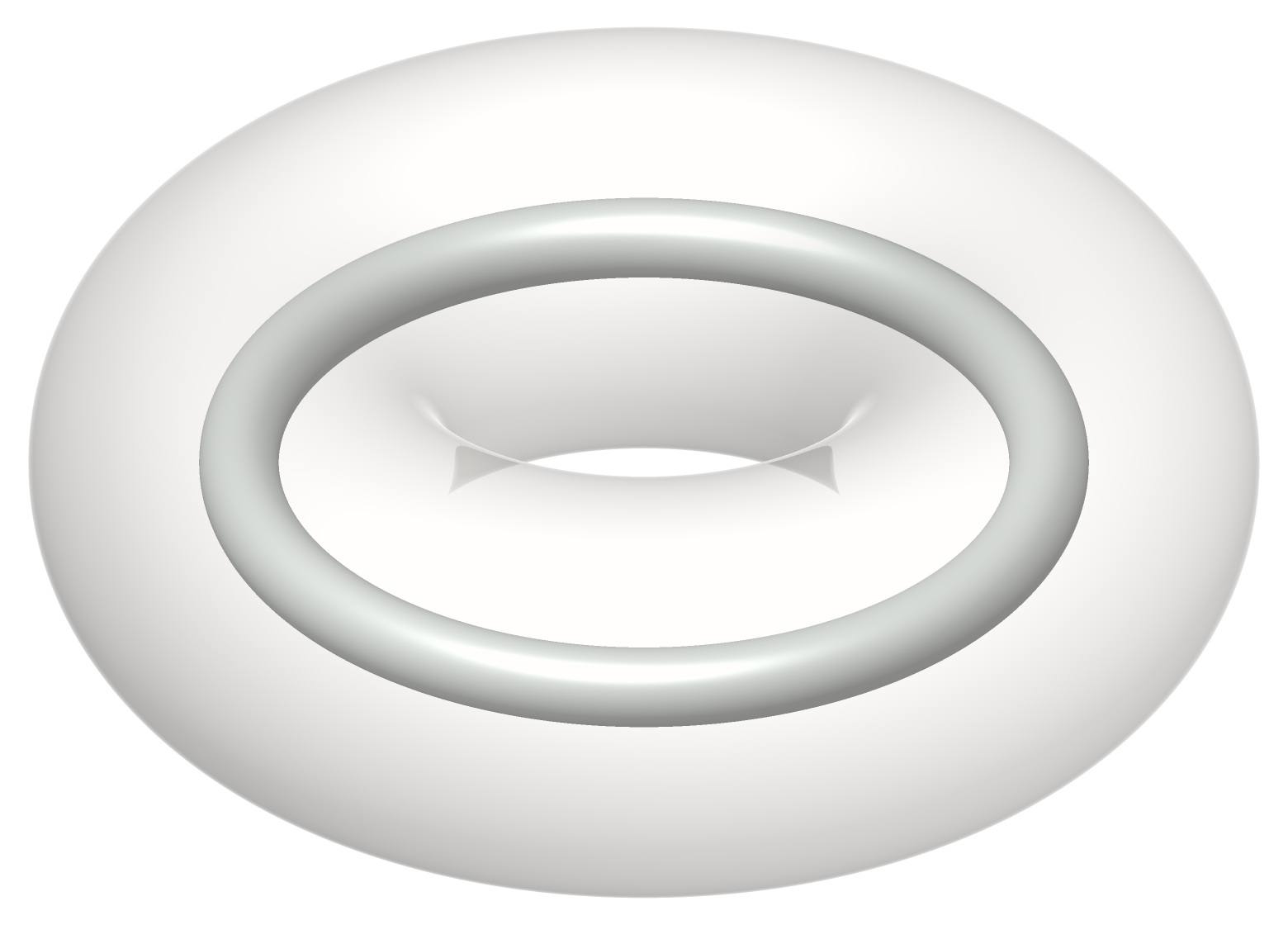}};
 \node at (0,-2.05) {\small (b)};
 \begin{scope}[xshift=4.7cm]
  \draw[black!35,very thin] (-2.995,.138)--(-.2,1.183);
  \draw[black!35,very thin] (-2.995,-.138)--(-.2,-1.183);
  \draw[black!70,thin] (-2.995,0) ellipse (.169 and .138);
  \fill[black!7] (0,0) circle (1.2);
  \draw[black,semithick] (0,0) circle (1.2);
  \draw[->,black,semithick] (0,0)--(-20:.72) node[right,inner sep=1.5pt] {\small $X$};
  \draw[->,black,semithick] (0,0)--(132:.72) node[above right,inner sep=1pt,xshift=-3pt] {\footnotesize $k'^{-1}Xk'$};
  \draw[->,black!60,thin] (-13:.36) arc (-13:125:.36);
  \fill[black] (0,0) circle (1.1pt);
  \node at (0,-2.05) {\small (c)};
 \end{scope}
\end{tikzpicture}
\caption{(a) The rotations in $\mathcal{T}$ move the north pole into the dark cap. (b) The group $\mathrm{SL}_2(\RR)$, drawn as the open region inside the outer torus, and the tube $\mathcal{T}_r$, drawn as the inner torus (cf.\ \cite[Figure~1]{JTZ}). (c) Multiplication by $k'\in \mathcal{K}$ from the right rotates the cross section of $\mathcal{T}_r$.}\label{fig:tube}
\end{figure}
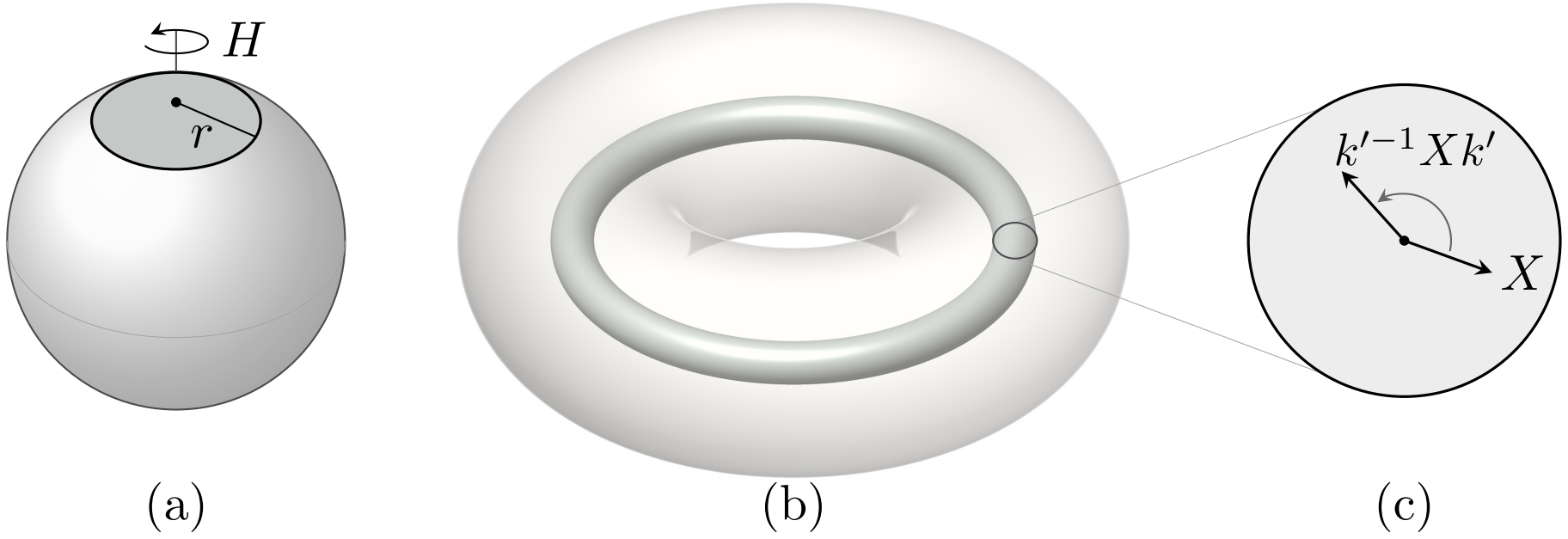

\begin{example}[A tube in $\mathrm{SO}_3(\RR)$]
  Let $0<r<\pi/2$, and let $\mathcal{T}\subseteq\mathrm{SO}(3)$ be the set of all rotations that move the north pole of the sphere by an angle of at most $r$ (Figure~\ref{fig:tube}(a)). Let $H=\mathrm{SO}_2(\RR)$ be the group of rotations around the vertical axis, and let $\mathcal{B}\subseteq\mathfrak{so}(3)$ be the disc of all infinitesimal rotations $X$ around horizontal axes with $|X|\le r$. Then every element of $\mathcal{T}$ is a product $h\exp(X)$ with $h\in H$ and $X\in\mathcal{B}$. Hence, $\mathcal{T}=H\exp(\mathcal{B})$ is a tube around the circle $H$, whose cross section is a disc. As $\mathcal{T}^2$ is this set for $2r$, we have
\[
 \mu(\mathcal{T}^2)=2(1+\cos r)\,\mu(\mathcal{T})<4\mu(\mathcal{T}).
\]
Thus, there is at most one factor $2$ for each direction of $\mathcal{B}$, and none for $H$. However small $r$ is, the doubling is bounded, but $\mathcal{T}^j=\mathrm{SO}_3(\RR)$ only for $j\ge\pi/r$. Hence, if we stay in a fixed power of $\mathcal{T}$, the model cannot be the whole group $\mathrm{SO}_3(\RR)$. It has to be a tube.  This is a basic example from~\cite{JTZ2}. 
\end{example}

\begin{example}[A tube in $\mathrm{SL}_2(\RR)$]
 The elements of $\mathrm{SL}_2(\RR)$ can be written in exactly one way as $k\exp(X)$, where $k\in \mathcal{K}=\mathrm{SO}(2)$ and $X$ is in the plane $\mathfrak p$ of symmetric matrices of trace $0$. For small $r>0$, let
\begin{equation}\label{tube}
 \mathcal{T}_r=\{k\exp(X):\ k\in \mathcal{K},\ X\in\mathfrak p,\ \|X\|\le r\},
\end{equation}
with the operator norm. This is again a tube around a circle, whose cross section is a disc (Figure~\ref{fig:tube}(b),(c)), but now its directions lead out of every compact set.
We have
\[
 k\exp(X)\cdot k'\exp(X')=kk'\cdot\exp(k'^{-1}Xk')\exp(X').
\]
If we rescale the disc to radius $1$, then $\exp(k'^{-1}Xk')\exp(X')$ becomes the sum of the two vectors up to an error $O(r^2)$, but the rotation of $X$ by $k'$ does not become small. Hence, up to a small error, $\mathcal{T}_r$ is the product of $\mathcal{K}$ and the unit disc in the semidirect product $\mathcal{K}\ltimes\mathfrak p$, and not in $\mathcal{K}\times\mathfrak p$. The same happens near a maximal compact subgroup of any connected Lie group, with an error $O(r)$.
\end{example}

In general, we need both kinds of directions. The first ones stay in a tube in a compact group, and the second ones become a ball in $\RR^n$. One can already see this in the inverse problem of nonabelian Brunn--Minkowski theorem~\cite{JTBM3} and growth in locally compact groups~\cite{Breuillard}.

\begin{definition}[Model set]\label{def:modelset}\label{def:tube}
Let $n\ge0$, and let $\mathcal{K}$ be a compact connected Lie group with a bi-invariant Riemannian metric, which acts on $\RR^n$ by rotations, that is, by a continuous homomorphism $\mathcal{K}\to\mathrm{SO}_n(\RR)$. Let $H$ be a closed subgroup of $\mathcal{K}$, and let $\mathcal{B}$ be a compact symmetric convex set with nonempty interior in the orthogonal complement of the Lie algebra of $H$, with $\mathrm{Ad}(h)\mathcal{B}=\mathcal{B}$ for $h\in H$. Then $\mathcal{T}=H\exp(\mathcal{B})$ is called a \textbf{convex tube} in $\mathcal{K}$, and the set
\begin{equation}\label{lintube}
 \mathcal{E}=\{cv:\ c\in \mathcal{T},\ v\in\RR^n,\ |v|\le1\}\subseteq \mathcal{K}\ltimes\RR^n
\end{equation}
is called a \textbf{model set}, with $n$ \textbf{noncompact directions}.
\end{definition}
In the first example, $\mathcal{K}=\mathrm{SO}_3(\RR)$ and $n=0$, so $\mathcal{E}=\mathcal{T}$. In the second one, $\mathcal{T}=\mathcal{K}=\mathrm{SO}_2(\RR)$ and $n=2$, and for the rigid motions above, $\mathcal{T}=\mathcal{K}=\mathrm{SO}_n(\RR)$. The second example also shows the semidirect product is necessary, as in an arbitrarily small scale the rotation still appears. 
%If $H=\{1\}$, then $\mathcal{T}$ is the image of a convex set, which may be long, and wind around a torus. If $\mathcal{T}=\mathcal{K}$, then $\mu(\mathcal{E}^2)=2^n\mu(\mathcal{E})$, with one factor $2$ for each noncompact direction and none for $\mathcal{K}$. 
For a connected Lie group $G$ with a maximal compact subgroup $\mathcal{K}$, the number $\mathrm{ndim}(G)=\dim G-\dim \mathcal{K}$ is called the noncompact Lie dimension of $G$. This is well-defined, see~\cite{JTZ}. It is $n$ for $\mathcal{K}\ltimes\RR^n$.

We now define the maps. To measure their errors, we fix an $\mathrm{Ad}(\mathcal{K})$-invariant Euclidean norm $|u|$ on the Lie algebra of $\mathcal{K}$, and let $B=\{(u,v):|u|^2+|v|^2\le1\}$ be the unit ball in the Lie algebra of $\mathcal{K}\ltimes\RR^n$. We choose the norm $|u|$ so large that $[B,B]\subseteq\frac1{300}B$ and that $\exp$ is injective on $3B$. We consider $B$ as part of the data of $\mathcal{E}$.
\begin{definition}[Model map]\label{def:roommap}
Let $\mathcal{E}$ be a model set, let $0<\theta\le1$, and set $U_\theta=\exp(\theta B)$. Let $A'$ be a symmetric subset of a group with $1\in A'$. A map $\varphi:A'\to\mathcal{E}$ with $\varphi(1)=1$ is a \textbf{model map} on $A'$ with error $\theta$ if
\begin{enumerate}
\item $\varphi(gh)\in\varphi(g)\varphi(h)U_\theta$ whenever $g,h,gh\in A'$,
\item $gh\in A'$ whenever $g,h\in A'$ and $\varphi(g)\varphi(h)U_\theta\subseteq\mathcal{E}$,
\item $\mathcal{E}\subseteq\varphi(A')U_\theta$.
\end{enumerate}
\end{definition}
In other words, $\varphi$ is almost multiplicative, two elements of $A'$ can be multiplied in $A'$ if the product of their images lies in $\mathcal{E}$ and is not too close to its boundary, and the image of $\varphi$ is almost all of $\mathcal{E}$. Conjugation by elements of $\mathcal{E}$ maps $U_\theta$ into $U_{1.01\theta}$. We call a model set together with a model map on $A'$ a \textbf{convex model} of $A'$.

\begin{example}
In the dihedral group of symmetries of a regular $m$-gon, let $r$ be a rotation of order $m$ and $s$ a reflection, so that $srs=r^{-1}$. For an integer $N\ge1$ with $4N<m$, define
\[
 I=\{r^j:|j|\le N\},\qquad\text{and}\qquad A=I\cup sI.
\]
Since $sI=Is$, we have $A^2=r^{-N}A\cup r^NA$. Thus $A$ is a $2$-approximate group. Two translates of $I$ cover $A$. Let $A'=I$, and take
\[
 \varphi:I\to [-1,1],\qquad \varphi(r^j)=j/N.
\]
Since $4N<m$, the powers $r^j$ with $|j|\le 2N$ are distinct. Thus for $|i|,|j|\le N$ the product $r^ir^j$ belongs to $I$ exactly when $i/N+j/N$ belongs to $[-1,1]$, and then $\varphi(r^ir^j)=i/N+j/N$. The image has spacing $1/N$, so this is a model map with error $1/(2N)$.

On the other hand, to construct such a model map one has to pass to a subset of $A$. Suppose that $\psi:A\to[-1,1]$ were a model map with error $\theta$. Each reflection $t\in sI$ satisfies $t^2=1$, and every $r^j\in I$ is a product $s(sr^j)$ of two such reflections. Applying condition (1) of model map to these two products gives
\[
 |\psi(t)|\le\theta/2,\qquad
 |\psi(r^j)|\le|\psi(s)|+|\psi(sr^j)|+\theta\le2\theta.
\]
For $\theta<1/3$ no image point is within $\theta$ of the endpoint $1$, contrary to condition (3). Thus, for any $0<\theta<1/3$, as soon as $N\ge1/(2\theta)$ we can model $I$ by the interval with error $\theta$, and this is impossible for $A$ itself.
\end{example}

There is no topology in the theorem. We only need a finitely additive measure which is invariant from both sides and defined for enough sets.
\begin{definition}[Invariant measure]\label{def:measure}
Let $A$ be a symmetric subset of a group, with $1\in A$. An \textbf{invariant measure} for $A$ is a function $\mu:\mathcal S\to[0,\infty)$ on a class $\mathcal S$ of subsets of the powers $A^j$, $j\ge1$, with $A\in\mathcal S$ and $\mu(A)>0$, such that the following holds for $S,T\in\mathcal S$ and $g\in\langle A\rangle$.
\begin{enumerate}
\item \emph{(Additive.)} $\mu(\emptyset)=0$, $\mu(S\cup T)+\mu(S\cap T)=\mu(S)+\mu(T)$, and $\mu(S)\le\mu(T)$ if $S\subseteq T$.
\item \emph{(Invariant from both sides.)} $\mu(gS)=\mu(Sg)=\mu(S)$.
\item \emph{(Defined for enough sets.)} The sets $S\cup T$, $S\cap T$, $ST$, $gS$, $Sg$, and $\{x\in\langle A\rangle:\mu(xS\cap T)\ge r\}$ for $r>0$, are in $\mathcal S$.
\end{enumerate}
\end{definition}
There are two basic examples. The first one is \emph{counting measure}, where $A$ is finite, and $\mathcal S$ is the set of finite subsets of $\langle A\rangle$. The second one is \emph{Haar measure}, where $A$ is a compact set with an interior point in a unimodular locally compact group, and $\mathcal S$ is the set of compact subsets of $\langle A\rangle$. Condition (3) is easy to check. For Haar measure, the last set is closed, since $\mu(xS\cap T)$ is continuous in $x$, and it lies in the compact set $TS^{-1}$.

We are now state the main theorem. All implied constants are absolute and effective.

\begin{theorem}[Convex model theorem]\label{convexmodel}
There is an absolute constant $C\ge1$ such that the following holds. Let $K\ge2$ and $0<\theta\le1$, and let $A$ be a $K$-approximate group with an invariant measure. There are a compact connected Lie group $\mathcal{K}$ which acts on $\RR^n$ by rotations, with
\[
 n\le\log K,\qquad\dim \mathcal{K}\le(C\log K)^C,
\]
a model set $\mathcal{E}$ given by a convex tube $\mathcal{T}$ in $\mathcal{K}$, a set $A'\subseteq A^C$, and a model map $\varphi:A'\to\mathcal{E}$ with error $\theta$, such that
\[
  A\subseteq XA'\quad\text{for a set $X$ with }|X|\le(2/\theta)^{(C\log K)^C}.
\]
Moreover, each of the sets $\mathcal{T}$, $\mathcal{E}$, and $A'$ are $K^C$-approximate groups. 
\end{theorem}

One important feature of the convex model theorem is, it captures the correct noncompact directions $\log K$. The next example shows that the tube structure $\mathcal T$ is necessary. At a small scale, the disc $\mathcal{B}$ in $\mathrm{SO}_3(\RR)$ also looks like a disc in $\RR^3$. However, if we treated all such directions as noncompact directions and remove $\mathcal T$, there could be more than $\log K$ of them because of the positive curvature inside compact groups.

\begin{example}[Sets of intermediate size in $\mathrm{SO}_n(\RR)$]
    Suppose $A\subseteq\mathrm{SO}_n(\RR)$ is a small ball of identity, and write $d=n(n-1)/2$ be the dimension of the group. Balls of identity in $\mathrm{SO}_n(\RR)$ grows with a factor in between $2^d$ and $2$ as the curvature is positive. When $A$ is not too small (in this case $\exp(-d\log n + O(d))$) we may have $\mu(A^2)=2^{d-1}\mu(A)$. Write $K=2^{d-1}$ the doubling constant. As $A$ is a ball, if we count all $d$ directions as noncompact directions, we will see $d>\log K$. One can show that $d-\log K$ can be arbitrarily large by enlarging $A$ a bit more.  
\end{example}

If we are happy with a coarser description of $A$, there is a quantitative trade-off. Indeed, if we relax the bound on $n$ to $n\leq \log^6 K$, we have enough room to absorb the effect of positive curvature. We can then discard $\mathcal T$ and take $A'\subseteq A^4$ such that the image of $A'$ under the model map contains all of $\mathcal K$. We obtain this as an intermediate step in the proof of Theorem~\ref{convexmodel}. Many constants $C$ can also be improved in this coarser version. On the other hand, an example of Breuillard and Tointon~\cite[Fact~4.18]{BrTo}, subsequently refined by Eberhard~\cite[Theorem~1.4]{Eberhard}, shows that one cannot hope for a polynomial bound in $K$ in Theorem~\ref{convexmodel}.

Theorem~\ref{convexmodel} also applies to unimodular locally compact groups, with the Haar measure. If $A$ is a $K$-approximate group in a locally compact group which has an interior point and is compact, or open with compact closure, then $\varphi$ can be chosen continuous, with $A'$ compact. The theorem can be also applied to finite approximate groups, where one can take $\mathcal {K}=\{1\}$ and hence $\mathcal{E}$ is a ball in a Euclidean space. One can then obtain the  nilprogression structure by a standard from the error control of the model map and the commutator shrinking trick as in \cite{BGT}.

\subsection{Proof overview}

The proof has two parts. In Part~1, we find a \textbf{Lie model} of $A$ with quantitative bounds. This consists of a subset $A'$ of a fixed power of $A$, such that few translates of $A'$ cover $A$, and a local homomorphism $\psi:A'\to L$ to a connected Lie group $L$, i.e., $\psi(gh)=\psi(g)\psi(h)$ if $g,h,gh\in A'$. Through $\psi$, the piece $A'$ looks like a ball in $L$: It is the inverse image of an open ball around $1$, and the image of $\psi$ is dense in this ball up to a small error.

However, the measure doubling of $A'$ might be much larger than that of $A$. For example, let $A\subseteq\mathrm{SO}(n)$ be the set of all rotations which move the north pole by at most a small angle. This is a thin tube around $H=\mathrm{SO}(n-1)$. Its doubling only comes from the $n-1$ directions orthogonal to $H$, and so $n$ is about $\log K$. But the set $A'$ which we get is only a short piece of this tube. It also has product growth along $H$, and its doubling is about $2^{\dim\mathrm{SO}(n)}\approx K^{\frac12\log K}$.

Part~2 fixes this, and proves the convex model theorem. It finds the directions in which $A$ closes up, like those of $H$, and fills them up. This gives a set $A''$ with doubling $K^{O(1)}$. In the example, $A''$ is the whole tube. In Theorem~\ref{convexmodel}, $A''$ is renamed as $A'$.

The two parts broadly follow the solution of the inverse problem for Kemperman's inequality by the authors \cite{JTK} (See also \cite{JTK19}), and can be seen as its conceptual generalization. They also incorporate ideas from the proof of the Gleason--Yamabe theorem \cite{Gleason, Yamabe}, from the work of Breuillard, Green, and Tao \cite{BGT}, and from works of the authors, Machado, and Zhang \cite{JTZ,JTZ2,JTBM2,Mac,JingFrei,JMT}.

We now briefly recall the result in \cite{JTK} and the strategy of its proof. Let $G$ be a connected compact group with $\mu(G)=1$, and let $X\subseteq G$ be compact with $0<\mu(X)<1/3$. Kemperman's inequality gives $\mu(X^2)\ge2\mu(X)$. In \cite{JTK}, it is shown that if $\mu(X^2)<(2+\eps)\mu(X)$ for a small $\eps>0$, then there are a continuous surjective homomorphism $\chi:G\to\mathbb T=\RR/\ZZ$ and a compact interval $I\subseteq\mathbb T$ with
\[
 X\subseteq\chi^{-1}(I),\qquad \mu_{\mathbb T}(I)\le(1+O(\eps))\mu(X),
\]
where the implied constant is absolute. Thus, $X$ looks like an interval in a circle, and one can call this an \emph{interval model theorem}. Here, $K$ is close to $2$, and there is only one direction.

The central idea in \cite{JTK} is to consider the pseudometric
\[
 d(g,h)=\tfrac12\,\mu(gX\triangle hX),
\]
which measures how much $gX$ and $hX$ differ. Using the condition $\mu(X^2)<(2+\eps)\mu(X)$, we show that $d$ is \textbf{almost linear} near the identity: If $g$ and $h$ hardly move $X$, then $d(gh,1)$ is nearly the sum or the difference of $d(g,1)$ and $d(h,1)$. With a sign, $d$ is then an approximate homomorphism from the set of these elements to $\RR$, which can be seen as an approximate version of the Lie algebra homomorphism of $\chi$. We then ``integrate'' it along products of such elements, and get an approximate homomorphism $\chi':G\to\mathbb T$. Here, a crucial idea called ``monitors'', which we will recall later, allows us to control the error. Finally, by a theorem of Grove, Karcher, and Ruh \cite{GKR} and of Kazhdan \cite{Kaz}, there is an honest homomorphism $\chi$ close to $\chi'$.

A pseudometric is also the right tool in our case. To see that this is plausible, imagine that we already know the conclusion. Then a piece of $A$ looks like a neighborhood of a compact subgroup of $\mathcal K$ in $\mathcal K\ltimes\RR^n$. Hence, there should be a pseudometric on $\langle A\rangle$ which resembles the canonical distance on $\mathcal K$ near the identity, and which also sees the directions of $\RR^n$. Our strategy is to construct such a pseudometric directly from $A$, as we did for $X$ in the inverse problem for Kemperman's inequality. Conceptually, it coarsely plays the role of an approximate Lie algebra homomorphism, and we recover the model map from it by a similar ``integration''. We now discuss the two parts.

\label{sec:introidea}\label{sec:uniform}\medskip\noindent\textbf{Part 1: from $A$ to the Lie model.} We modify the pseudometric from the inverse problem for Kemperman's inequality, using ideas from the proofs of the Peter--Weyl theorem and of the Gleason--Yamabe theorem, and from the work of Breuillard, Green, and Tao \cite{BGT}. From the new pseudometric, we then obtain the local homomorphism to a Lie group.

\smallskip\noindent\emph{Reducing to locally compact groups up to a resolution.} The setting of the inverse problem for Kemperman's inequality is a compact group, whereas our group $\langle A\rangle$ has no topology. We bring our problem closer to this setting by adapting the proof of Hrushovski's Lie model theorem \cite{Hru} by Breuillard, Green, and Tao \cite{BGT}. There, one passes to a limit, in which $A$ becomes a neighborhood of $1$ in a locally compact group. As the limit gives no bounds, we instead make only finitely many steps of a construction of Sanders \cite{SandersBS} and of Massicot and Wagner \cite{MW}. Then $\langle A\rangle$ is \textbf{locally compact up to a resolution}: Finitely many translates of a neighborhood of $1$ of a fixed small size cover $A$, but we know nothing about smaller neighborhoods. This also applies if $A$ is finite and large. Let $\tilde\mu$ be the left Haar measure of this group, which is in general different from the original measure $\mu$.

\smallskip\noindent\emph{The compact case.} We warm up with the case where $\langle A\rangle$ is an honest compact group, and not much larger than $A$. The naive attempt is to use the pseudometric $\frac12\tilde\mu(gA\triangle hA)$, as in \cite{JTK}. But for $K$-approximate groups, there are two problems. First, $A$ can be very rough and still have small doubling. If $A$ is a random half of a finite group, then every $g\ne1$ moves about half of $A$ off $A$. We therefore \emph{smooth} $A$, as Croot and Sisask \cite{CrootSisask}. Let $f(x)$ be the proportion of all $b\in A$ with $x\in bA^2$, and let $\phi$ be a high power of $f$, normalized in $L^2(\tilde\mu)$. For the random half, $\phi$ is constant.

Second, the set $X$ in the inverse problem for Kemperman's inequality behaves like an interval, but the smoothed $A$ behaves like an open set in a Lie group, and there may be many directions in which we can translate it. The solution is to look at eigenvalues, as in the proof of the Peter--Weyl theorem. Let $T_g\phi(x)=\phi(g^{-1}x)$, and normalize $\tilde\mu$ to have total mass $1$. We consider the operator
\[
 S=\int T_x\phi\otimes T_x\phi\,\mathrm{d}\tilde\mu(x),\qquad\text{i.e.,}\qquad Sw=\int\langle w,T_x\phi\rangle\,T_x\phi\,\mathrm{d}\tilde\mu(x)
\]
on $L^2(\tilde\mu)$. Its eigenspaces show the main directions of the translates of $\phi$. It is positive and has trace $1$. Hence, the eigenspaces of $S$ for all eigenvalues $\ge\alpha$ have total dimension $\ell\le1/\alpha$. As $\tilde\mu$ is invariant, $S$ commutes with every $T_g$. Thus, $\langle A\rangle$ acts on the sum of these eigenspaces by orthogonal matrices, and we get a homomorphism $\rho$ to $\mathrm O(\ell)$. If $\alpha$ is small enough, its kernel lies in $A^6$. The pseudometric we want is now the distance of matrices $d(g,h)=|\rho(g)-\rho(h)|$. This case is only a heuristic, and we do not treat it separately in the proof.

\smallskip\noindent\emph{The general case.} In general, $\langle A\rangle$ is only locally compact up to a resolution, or it is much larger than $A$, and we cannot average over all translates to get an invariant probability measure. We proceed along the lines of the proof of the Gleason--Yamabe theorem.

The first step is to find a replacement for a compact subgroup. In the proof of the Gleason--Yamabe theorem, one chooses an open neighborhood $U$ of $1$ such that all sufficiently small subgroups are trapped in a compact group $Q\subseteq U$. We cannot do this, since our group is locally compact only up to a resolution. Instead, let $U$ be the set of all $g$ for which $\phi$ and $T_g\phi$ overlap, where $\phi$ is defined as before. One can show that $A\subseteq U\subseteq A^6$. We find a unit vector $v$ in $L^2(\tilde\mu)$, the \textbf{center}, and let $\mathcal Q$ be the set of all $x$ for which $T_x\phi$ is close to $v$ in the norm of $L^2(\tilde\mu)$. Intuitively, the translates $T_x\phi$ are points on the unit sphere of $L^2(\tilde\mu)$, and $v$ is the middle of a region where many of them cluster, like the normalized average of all $T_x\phi$ with $x\in Q$ if there is a compact group $Q$. Any two of these translates overlap, and so $\mathcal Q$ is trapped in $U$. The set $\mathcal Q$ takes the place of $Q$. It need not be a group, but intuitively, it is a ``tube around a group''.

\begin{figure}[ht]
\centering
\begin{tikzpicture}[>=stealth,scale=.95]
 \begin{scope}
  \draw[ink,semithick] (0,.55) circle (.8);
  \foreach \t in {0,20,...,340} \fill[ink] ($(0,.55)+(\t:.8)$) circle (1.6pt);
  \draw[->,black] ($(0,.55)+(25:1.05)$) arc (25:65:1.05) node[midway,above right,inner sep=1pt] {\small $g$};
  \node[align=center,anchor=north] at (0,-.75) {\small (a) a compact group:\\ \small all points count equally};
 \end{scope}
 \begin{scope}[xshift=4.25cm]
  \fill[black!10] (-1.15,0) rectangle (1.15,1.15);
  \draw[black!60,thin] (-1.9,0)--(1.9,0);
  \draw[ink,thick] (-1.15,0)--(-1.15,1.15)--(1.15,1.15)--(1.15,0);
  \draw[black!65,thick,densely dashed] (-.97,0)--(-.97,1.15) (1.15,1.15)--(1.33,1.15)--(1.33,0);
  \foreach \x in {-1.7,-.7,-.35,0,.35,.7,1.6} \fill[ink] (\x,0) circle (1.4pt);
  \foreach \x in {-1.13,-1.09,-1.05,-1.01,1.18,1.22,1.26,1.3} \fill[ink] (\x,0) circle (1.4pt);
  \draw[->,black] (-.2,1.4)--(.2,1.4) node[right,inner sep=2pt] {\small $g$};
  \draw[<->,black] (-1.15,-.25)--(1.15,-.25) node[midway,below,inner sep=1.5pt] {\small $\mathcal Q$};
  \node[align=center,anchor=north] at (0,-.75) {\small (b) equal weights:\\ \small many points move out};
 \end{scope}
 \begin{scope}[xshift=8.35cm]
  \fill[black!10] plot[domain=-1.15:1.15,samples=60] (\x,{1.15*(1-(\x/1.15)^2)^2}) -- cycle;
  \draw[black!60,thin] (-1.9,0)--(1.9,0);
  \draw[ink,thick] plot[domain=-1.15:1.15,samples=60] (\x,{1.15*(1-(\x/1.15)^2)^2});
  \draw[black!65,thick,densely dashed] plot[domain=-.97:1.33,samples=60] (\x,{1.15*(1-((\x-.18)/1.15)^2)^2});
  \foreach \x in {-1.7,-.7,-.35,0,.35,.7,1.6} \fill[ink] (\x,0) circle (1.4pt);
  \foreach \x in {-1.13,-1.09,-1.05,-1.01,1.18,1.22,1.26,1.3} \fill[ink] (\x,0) circle (1.4pt);
  \draw[->,black] (-.2,1.4)--(.2,1.4) node[right,inner sep=2pt] {\small $g$};
  \draw[<->,black] (-1.15,-.25)--(1.15,-.25) node[midway,below,inner sep=1.5pt] {\small $\mathcal Q$};
  \node[align=center,anchor=north] at (0,-.75) {\small (c) fading weights:\\ \small they hardly change};
 \end{scope}
\end{tikzpicture}
\caption{The weights, and the weights after a translation by $g$ (dashed). In (c), the edge hardly counts.}\label{fig:ideaweight}
\vspace{-1.5mm}
\end{figure}
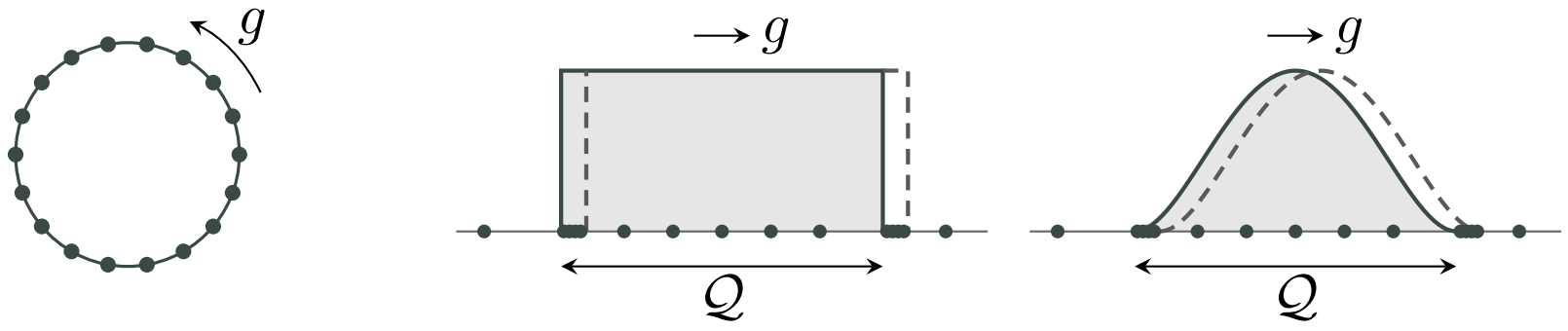

Tao pointed out informally that a suitable approximate version of the Peter--Weyl theorem would likely be enough to get bounds for approximate groups. Our key observation is that \emph{for a Peter--Weyl theorem, one only needs from $Q$ that it has an invariant probability measure}. We define one on $\mathcal Q$, up to an error. For the moment, $g$ is short if $\|T_gv-v\|$ is small. Even for short $g$, the sets $g\mathcal Q$ and $\mathcal Q$ can differ a lot, since there may be many points exactly at the edge. We therefore use weights which fade out towards the edge (Figure~\ref{fig:ideaweight}). The weight of $x$ depends on how close $T_x\phi$ is to $v$, and we choose $v$ such that it is itself a multiple of the weighted average of all $T_x\phi$. If we multiply $\tilde\mu$ by the weights and normalize, we get a probability measure $\nu$ on $\mathcal Q$, and $g$ changes it only by an amount proportional to $\|T_gv-v\|$. Hence, for short $g$, $\mathcal Q$ with $\nu$ behaves like a compact group with its Haar measure.

We now apply the argument of the compact case to the operator $S_\nu=\int T_x\phi\otimes T_x\phi\,\mathrm{d}\nu(x)$. For short $g$, the measure $\nu$ is close to its translate by $g$. Hence, $S_\nu$ almost commutes with $T_g$, and its eigenspaces for the larger eigenvalues are almost invariant. This gives us the following rough form of a \textbf{weighted Peter--Weyl theorem}, where $|\cdot|$ is the Hilbert--Schmidt norm. There is a subspace $W$ of $L^2(\tilde\mu)$ of dimension $\ell=O(\log^3K)$ such that the orthogonal projection $P$ from $L^2(\tilde\mu)$ to $W$ satisfies
\[
 |(1-P)T_gP|\le O(\log^{18}K)\,\|T_gv-v\|,\qquad |P(T_g-1)P|\ge\tfrac38\|T_gv-v\|
\]
for all $g$ for which $\|T_gv-v\|$ is at most a small multiple of $\log^{-3}K$. Here, $PT_gP$ is the matrix of $T_g$ on $W$, and $(1-P)T_gP$ is the part of $T_g$ which leads out of $W$. So $W$ is almost invariant, and it detects how $g$ moves $v$. 

Let $\rho(g)\in\mathrm O(\ell)$ be the orthogonal matrix closest to $PT_gP$, and let $d(g,h)=|T_gP-T_hP|$ and $d(g)=d(g,1)$. We can show $\rho$ is a homomorphism up to a quadratic error, and $d(g)$ is comparable to the size of $\rho(g)-1$: If $d(g)$ and $d(h)$ are at most  $\log^{-18}K$, then
\[
 |\rho(gh)-\rho(g)\rho(h)|\le2\big(d(g)+d(h)\big)^2
\]
and $\frac12|\rho(g)-1|\le d(g)\le O(\log^{18}K)\,|\rho(g)-1|$. Moreover, such $g$ lie in $A^6$, and for $0<\eta\le\frac1{10}$, the set $A$ is covered by $\exp\big(O(\log^9K+\log^6K\log\frac1\eta)\big)$ translates of the ball $\{d<\eta\}$.

This $d$ is the pseudometric we want. If $A$ is a compact group, then $\nu$ is its Haar measure. From now on, $C$ stands for numbers of the form $(c\log K)^c$, where $c$ is an absolute constant, and $g$ is \textbf{short} if $d(g)\le r_0$, for a fixed small radius $r_0\ge1/C$.

\smallskip\noindent\emph{From the pseudometric to the Lie group.} We now ``integrate'' as in \cite{JTK}, with $d$ as a witness. There, short elements move along the only direction, and $d$ tells us how far. Here, there are many directions, which need not commute. The matrices $\rho(g)$ show us these directions, but not their bracket: For two elements of size $\eta$, it has size $\eta^2$, like the error of $\rho$. The key idea is to \emph{take the multiplication from $A$, where it has no error, and to use $d$ only as a witness that it behaves as in a Lie group}. This works because $d$ is a Gleason metric: If $g,\ldots,g^k$ and $h$ are short, then
\[
 C^{-1}k\,d(g)\le d(g^k)\le k\,d(g),\qquad d([g,h])\le C\,d(g)d(h).
\]
Both of these properties follow from the inequality $|Z(gh)-Z(g)-Z(h)|\le d(g)d(h)$ for the matrix $Z(g)=P(T_g-1)P$, whose size is comparable to $d(g)$ up to a factor $C$.
By the first property, the powers of a short element move along a line. So all small subgroups lie in the compact group $N=\{d=0\}$, and we divide by it. By the second property, we can add two such lines, as in a Lie algebra.

Arbitrarily short elements give us one-parameter subgroups in the limit. But some directions of $A$ may be discrete, and if $A$ is finite, all of them are. The idea is to \emph{treat a long finite direction as if it were infinite}. After dividing by the continuous directions, we take a shortest element $u\ne1$, as in \cite{BGT}. For short $g$, the commutator $[g,u]$ is even shorter, and so it is $1$. Hence, $u$ is central near $1$, and its powers give us a new direction, even if they close up far away from $A$. We divide by $u$, and continue for at most $C$ steps. As $u$ can still act on the continuous directions, we put them together by semidirect products. This procedure gives us the Lie model $\psi:A'\to L$, where $L$ is simply connected of dimension at most $C$. As we took the multiplication from $A$, $\psi$ is multiplicative without any error.

\smallskip\noindent\emph{Error control and quasipolynomial bounds.} There are two main difficulties in getting quasipolynomial bounds. First, we have to go down to elements of size $\exp(-C)$. If we smooth $A$ and use equal weights, then the error has a fixed size, and to make it so small, we would need $\exp(\exp(C))$ translates to cover $A$. This is why we use fading weights and the special choice of $v$: The error is then small compared with $d(g)$, however small $d(g)$ is, and balls of radius $\exp(-C)$ only cost $\exp(C)$ translates. Second, we add up to $C$ directions one after the other. If each of them raised the constants to a power, the bounds would again be of the form $\exp(\exp(C))$. We show that each of them only costs a factor. For this, it is important that the multiplication of $A$ is exact, so that the errors do not add up.

\medskip\noindent\textbf{Part 2: from the Lie model to the convex model.} Recall that we have found $A'$, contained in a fixed power of $A$, which looks like a ball in a Lie group. The issue is that $A'$ might have expansion $2^{(c\log K)^c}$, as the Lie group can have dimension $(c\log K)^c$. So we want to find $A''$, contained in another fixed power of $A$, which has expansion $K^{O(1)}$.

An example to keep in mind is that $A$ is a union of several translates of a \textbf{tube}. This is a set $\mathcal T=H\exp(\mathcal B)$, where $H$ is a closed subgroup of a compact Lie group, and the cross section $\mathcal B$ is a convex set of directions orthogonal to $H$. For example, if $H$ is a circle in $\mathrm{SO}_3(\RR)$ and $\mathcal B$ is a disc, then $\mathcal T$ is a solid torus around $H$. (Here, we ignore the noncompact directions.) On the other hand, $A'$ is only a short piece of the tube around the identity, and it cannot see that the tube closes up along $H$. We would like to ensure that $A''$ looks like the whole tube.

To find $A''$, we start in $A'$, go on in each ``direction'', and see what happens in $A$. The paths which we get stay close to a closed subgroup $H$. We have to find $H$, and the ``directions'' in it which come back. The crucial difficulty is that $A'$ is much smaller than $A$, and so a naive choice of ``directions'' leads to an unacceptable error. The solution is the idea of ``monitors'' from \cite{JTK}, which we review next. In fact, we already encountered this difficulty at the previous integration step, but we choose to only discuss it here.

\smallskip\noindent\emph{Monitors in the argument for Kemperman's inequality.} In \cite{JTK}, \emph{the group $G$ plays the role of our approximate group $A$}, and what we know about $G$ is only local: Let $N(\lambda)$ be the set of all $g$ with $d(g)=d(g,1)\le\lambda$, where $\lambda$ is a small fraction of $\mu(X)$. As there is only one direction, we can give each $g\in N(\lambda)$ a sign, and $t(g)=\pm d(g)$ satisfies $t(gh)\approx t(g)+t(h)$. So $N(\lambda)$ plays the role of $A'$, and it looks like an interval in $\RR$. To extend $t$ to $G$, we ``integrate'': We write $g$ as the product of a sequence $(g_1,\ldots,g_m)$ in $N(\lambda)$, and take its \textbf{total weight} $t(g_1)+\dots+t(g_m)$. However, the errors add up, and there are sequences with product $1$ whose total weight is not $0$.

\begin{figure}[ht]
\centering
\begin{tikzpicture}[>=stealth,scale=.75]
 \begin{scope}[yshift=1cm]
  \draw[black!60,thin] (-.3,0)--(4.6,0);
  \foreach \x in {0,.7,...,4.2} \draw[ink,fill=ink!25,fill opacity=.45] (\x,0) ellipse (.48 and .3);
  \foreach \x in {0,.7,...,3.5} \draw[->,ink] (\x,.05) to[bend left=70] ({\x+.68},.05);
  \foreach \x in {0,.7,...,4.2} \fill[ink] (\x,0) circle (1.3pt);
  \node[anchor=north] at (0,-.35) {\small $0$};
  \node[anchor=north] at (4.2,-.35) {\small $\omega$};
  \node[align=center,anchor=north] at (2.1,-1.15) {\small (a) steps forward, and\\ \small the monitors around them};
 \end{scope}
 \begin{scope}[xshift=9.2cm,yshift=1.05cm]
  \draw[black!60,thin] (0,0) circle (.85);
  \foreach \k in {0,...,5} \draw[ink,fill=ink!25,fill opacity=.45,rotate around={\k*60:(0,0)}] (0,-.85) ellipse (.52 and .24);
  \foreach \k in {0,...,5} \fill[ink] ({-90+60*\k}:.85) circle (1.3pt);
  \node[anchor=west,inner sep=2pt] at (.65,-.98) {\small $0=\omega$};
  \node[align=center,anchor=north] at (0,-1.3) {\small (b) the last monitor meets the\\ \small first one, and we get a circle};
 \end{scope}
\end{tikzpicture}
\vspace{-2mm}
\caption{The monitors in the argument for Kemperman's inequality.}\label{fig:ideacircle}
\vspace{-2mm}
\end{figure}
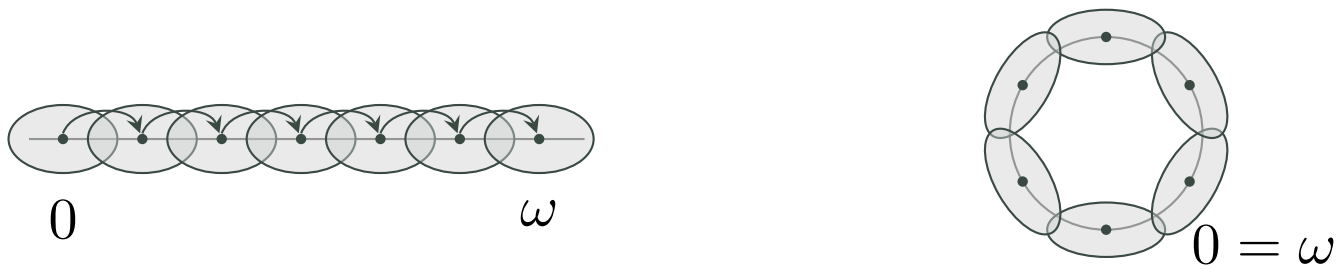

The solution is to fix one good sequence with product $1$, which always goes forward. \emph{It walks around the circle which we want to find.} Its total weight $\omega>0$, chosen as small as possible, is the \textbf{returning weight}, i.e., the length of the circle. The \textbf{monitors} are the translates $g_1\cdots g_iN(4\lambda)$, and they cover $G$ (Figure~\ref{fig:ideacircle}). So we can start from the nearest monitor: We write $g=g_1\cdots g_iw$ with $w\in N(4\lambda)$, and set $\chi'(g)=t(g_1)+\dots+t(g_i)+t(w)$ in $\RR/\omega\ZZ$. The key observation is that the total error is then a small fraction of $\omega$, however many monitors there are.

\smallskip\noindent\emph{Monitors and returning weights in our situation.} The counterpart of a monitor above is the part of $A$ over a small ball in $H$. Now there are many directions, and we have to find out which come back. A more detailed comparison is given in the table below:
\begin{center}
\small\renewcommand{\arraystretch}{1.12}
\begin{tabular}{@{}l@{\quad}l@{\quad}l@{}}
 & \emph{Kemperman's inequality} & \emph{our situation}\\[1pt]
local map & $t:N(\lambda)\to\RR$ & $\psi:A'\to\hat{L}$\\
pseudometric & $d(g)=|t(g)|$ & essentially the norm $|\log\psi(g)|$\\
total weight & the sum $t(g_1)+\dots+t(g_m)$ & the product $\psi(g_1)\cdots\psi(g_m)$\\
returning weight & the number $\omega$ & elements of $\hat{L}$, with winding\\
model & $\RR/\omega\ZZ$ & $\mathcal K\ltimes\RR^n$, on a small scale\\
monitor & a translate of $N(4\lambda)$ & part of $A$ over a small ball in $H$\\
they lie along & a circle & a closed subgroup $H$
\end{tabular}
\end{center}
Here, $|\cdot|$ is a Euclidean norm on the Lie algebra of $L$. So the pseudometric $d$ from Part~1 is still there, in the form of this norm. The monitors now lie along a closed subgroup $H$ near which $A$ stays. The returning weights are the total weights of sequences with product $1$, where we also record how often the sequence winds around the circles in $H$.

There are several new difficulties. First, \emph{we have to find $H$}. In a compact group, this is due to Machado \cite{Mac}. In general, $H$ can have noncompact directions, but the Kunze--Stein phenomenon \cite{KS,Cow} suggests that $A$ does not go far in them, and we show that this is true. Second, \emph{the monitors can be distorted}: If $H$ is not compact, then a small ball in $H$ can become very long and thin when we conjugate it by an element of $A$. However, this does not matter on average, since $A$ is spread out along $H$. Finally, there is also extra work to show that the set $A''$ constructed in this way is indeed contained in a fixed power of $A$.

\smallskip\noindent\emph{Error control and quasipolynomial bounds.} The Kunze--Stein phenomenon and the results of Machado do not give us the bounds that we need. We replace them by more effective arguments, whose key idea is similar to one of Babai, Nikolov, and Pyber \cite{BNP} for finite groups: On a compact semisimple group, a bounded density has small Fourier coefficients in all representations of large dimension. We use this for compact subgroups of $H$. It shows that the product of two random elements of $A$ is so evenly distributed along $H$ that the distortion of the monitors does no harm.

Even then, a direct argument only gives bounds of the form $\exp(\exp(C))$: The monitors have to be small in terms of the density of $A$ along $H$, and the tube around $H$ has to be still thinner. But the density depends on this width, and in a thinner tube, $H$ may become larger. This can take $C$ steps, and each raises all constants to a power. The key idea is that \emph{three approximations} of $H$ are enough, each much more precise than the one before. For a simple factor which does not change from one to the next, we take the density from the earlier one, and the width from the later one. If it changes, a weaker inequality is enough, since there are then more compact directions.

\subsection{AI Statement}
We have been working on this problem since 2018. The authors developed the proof strategy and formulated the key definitions, many of whose underlying ideas already appeared in our earlier works. We used LLM to assist with some of the technical details of the proofs, in particular controlling the error and obtained the desired quasipolynomial bound.

\subsection{Independent and concurrent work} 

One of the main applications of our convex model theorem is an effective version of the Breuillard--Green--Tao theorem on the structure of finite approximate groups, with quasipolynomial bounds. Such a result was recently obtained independently by Gupta~\cite{Gupta} using a different approach.

We are currently writing up the full paper and expect to make it available in a month or two. In the meantime, we have decided to announce our results and give an overview of the proofs in what we hope is sufficient detail for interested readers to reconstruct our arguments.

\bibliographystyle{amsalpha}
\bibliography{reference}
\end{document}